\documentclass{amsart}
\usepackage[T1]{fontenc}
\usepackage{lmodern,amsmath,amssymb,mathtools,microtype,needspace}
\usepackage{booktabs,array,multirow}
\usepackage{comment}
\usepackage{enumitem}
\usepackage[hidelinks]{hyperref}
\numberwithin{equation}{section}

\newtheorem{theorem}{Theorem}[section]
\newtheorem{proposition}[theorem]{Proposition}
\newtheorem{lemma}[theorem]{Lemma}
\newtheorem{corollary}[theorem]{Corollary}
\theoremstyle{definition}
\newtheorem{definition}[theorem]{Definition}

\theoremstyle{remark}

\newcommand{\loc}{\mathrm{loc}}

\newcommand{\im}{\operatorname{im}}

\providecommand{\href}[2]{#2}

\title[Geometric and measure rigidity]{Geometric and measure rigidity on sub-Finsler manifolds under log-concavity}
\author{Yuan-He Wang}
\address{School of Mathematics, Shandong University, 27 Shanda Nanlu, Jinan, Shandong 250100, China}
\email{yuanhewang@mail.sdu.edu.cn}
\subjclass[2020]{Primary 53C23; Secondary 53C24, 53C17, 53C60}
\keywords{Sub-Finsler geometry, log-concave measures, measure rigidity, geometric rigidity, curvature-dimension condition}

\begin{document}
\begin{abstract}
This note studies geometric and measure rigidity on smooth sub-Finsler manifolds.
We prove that any full-support Radon measure that is locally log-concave up to bounded distortion can be written as $e^{-V}\nu$, with $V\in L^{\infty}_{\mathrm{loc}}$ and $\nu$ any positive volume density.
The decay rate of the distortion governs both the regularity of $V$ and the rank of the horizontal distribution. 
In particular, $\mathsf{MCP}(K,N)$ attains the fastest decay rate compatible with genuinely sub-Finsler geometries, and whereas no such manifold carrying a full-support Radon measure satisfies $\mathsf{CD}(K,\infty)$.
\end{abstract}
\maketitle
\tableofcontents

\section{Introduction}

A classical theorem of Borell~\cite{Bor75} states that a full-support Radon measure \(\mathfrak m\) on \(\mathbb R^n\) is log-concave if and only if \(\mathfrak m=e^{-V}\,dx\) for some convex function \(V:\mathbb R^n\to\mathbb R\).
On a smooth complete Riemannian manifold \((M,g)\), Han~\cite{Han20} proved that every full-support Radon measure \(\mathfrak m\) satisfying the measure contraction property \(\mathsf{MCP}(K,N)\)~\cite{Oht07,Stu06b} or the curvature-dimension condition \(\mathsf{CD}(K,\infty)\)~\cite{Stu06a,Stu06b,LV09} takes the form \(\mathfrak m=e^{-V}\,\mathrm{vol}_g\), with \(V\) locally bounded or locally semiconvex, respectively.

In this note, we study a relaxed form of log-concavity that all three conditions above imply on bounded sets.
Let \(M\) be a smooth sub-Finsler manifold of dimension \(n\) and \(\mathfrak m\) a full-support Radon measure on \(M\).
For a function \(\Phi:(0,1)\to\mathbb R\), the measure \(\mathfrak m\) is said to be \emph{\(\Phi\)-log-concave} on an open set \(U\subset M\) if
\[
\mathfrak m(Z_t(A,B))
\ge e^{-\Phi(t)}\mathfrak m(A)^{1-t}\mathfrak m(B)^t
\]
for all compact \(A,B\subset U\) and \(0<t<1\).
Here \(Z_t(A,B)\) is the set of all points \(\gamma(t)\) where \(\gamma:[0,1]\to M\) is a constant-speed minimizing geodesic with \(\gamma(0)\in A\) and \(\gamma(1)\in B\).
In the constant case \(e^{-\Phi(t)}\equiv\beta\), the measure \(\mathfrak m\) is said to be \emph{\(\beta\)-log-concave} on \(U\).

\begin{theorem}[Measure rigidity]\label{thm:intro-measure-rigidity}
Suppose that \(\mathfrak m\) is \(\beta\)-log-concave on \(U\) for some constant \(\beta>0\). Then for every smooth positive volume density \(\nu\) on \(U\),
\[
\mathfrak m|_U=e^{-V}\nu
\qquad
\text{for some $V\in L^\infty_{\mathrm{loc}}(U,\nu)$}.
\]
\end{theorem}

On bounded open sets, the hypothesis of Theorem~\ref{thm:intro-measure-rigidity} follows from \(\mathsf{MCP}(K,N)\), \(\mathsf{CD}(K,\infty)\), or Milman's quasi-curvature-dimension condition \(\mathsf{QCD}(Q,K,N)\)~\cite{Mil21}.
The theorem is thus nonvacuous on genuinely sub-Riemannian and sub-Finsler manifolds.

\begin{theorem}[Density regularity and geometric rigidity]\label{thm:intro-distorted-regularity}
Suppose that \(\mathfrak m\) is \(\Phi\)-log-concave on \(U\) for some bounded function \(\Phi:(0,1)\to\mathbb R\). Then for every smooth positive volume density \(\nu\) on \(U\), there exists a function \(V:U\to\mathbb R\) such that
\[
\mathfrak m|_U=e^{-V}\nu
\]
and the conclusions of Table~\ref{tab:distorted-regularity} hold under the corresponding hypotheses.
Here \(\mathsf{BM}(K,\infty)\) denotes the Brunn--Minkowski inequality
\[
\mathfrak m(Z_t(A,B))
\ge
e^{\frac K2t(1-t)\Theta^2}
\mathfrak m(A)^{1-t}\mathfrak m(B)^t,
\qquad 
\Theta:=
\begin{cases}
\displaystyle\inf_{x\in A,\,y\in B}d(x,y), & K\ge 0,\\
\displaystyle\sup_{x\in A,\,y\in B}d(x,y), & K<0.
\end{cases}
\]
\end{theorem}

\begin{table}[htpb]
\caption{Regularity of $V$ and rank of $\mathcal D$}
\label{tab:distorted-regularity}
\centering
\renewcommand{\arraystretch}{1.25}
\begin{tabular}{>{\centering\arraybackslash}p{.25\linewidth}>{\centering\arraybackslash}p{.4\linewidth}>{\centering\arraybackslash}p{.25\linewidth}}
\toprule
Hypothesis & Regularity of $V$ & Rank of $\mathcal D$\\
\midrule
$O(1)$ & Locally bounded & \multirow{3}{*}{Possibly $<n$}\\
$o(1)$ & Continuous & \\
$O(t\log(1/t))$ & $C^{0,\alpha}_{\loc}$ for some $\alpha\in(0,1)$ & \\
\cmidrule{3-3}
$o(t\log(1/t))$ & $C^{0,\alpha}_{\loc}$ for every $\alpha\in(0,1)$ & \multirow{3}{*}{Identically $n$}\\
$O(t)$ & Locally Lipschitz & \\
$\mathsf{BM}(K,\infty)$ & Locally semiconvex & \\
\bottomrule
\end{tabular}
\par\smallskip

\end{table}

One consequence of Theorem~\ref{thm:intro-distorted-regularity} is to clarify the critical role of \(\mathsf{MCP}(K,N)\).
On bounded sets, its distortion attains the fastest order of decay admissible on genuinely sub-Finsler manifolds, namely \(\Phi(t)=O(t\log(1/t))\).
Here \(V\) is already locally H\"older continuous and \(\mathcal D\) may still have arbitrarily large corank (as in ideal generalized H-type groups~\cite{BR19}), whereas any faster decay \(\Phi(t)=o(t\log(1/t))\) forces the structure to be Finsler.

The failure of curvature-dimension bounds in sub-Riemannian and sub-Finsler geometry has been widely studied for smooth reference measures~\cite{Jui09,RS23,MR26a,MR26b}.
Applying Gigli's splitting theorem~\cite[Theorem~1.4]{Gig26} to tangent cones, Navarro and Pan~\cite[Theorem~A]{NP26} recently established this rigidity for arbitrary full-support Radon measures on sub-Riemannian manifolds under \(\mathsf{CD}(K,N)\) with \(1<N<\infty\).
Theorem~\ref{thm:intro-distorted-regularity} thus settles the case \(N=\infty\) left open in~\cite[Remark~1.1(3)]{NP26} and extends their result to the sub-Finsler setting.

\begin{corollary}
Let \((M,d)\) be a smooth sub-Finsler manifold with \(\mathcal D\neq TM\). Then for every full-support Radon measure \(\mathfrak m\) on \(M\), the metric measure space \((M,d,\mathfrak m)\) fails to satisfy \(\mathsf{CD}(K,\infty)\) for any \(K\in\mathbb R\).
\end{corollary}

The most delicate part of this note is the proof of Theorem~\ref{thm:intro-measure-rigidity}.
In local coordinates, it amounts to establishing the two-sided estimate
\[
\mathfrak m(B_r(x))\asymp r^n
\qquad
\text{as $r\downarrow0$},
\]
locally uniformly in \(x\).
The main step is the lower bound, from which the upper bound follows readily by a similar interpolation argument.

Leaving aside the geometric details, let us sketch the idea behind the lower bound.
Suppose for contradiction that it fails on a suitable compact set \(K\subset U\).
Then we can find \(r_j\downarrow0\) and points \(x_j\to x_0\) in \(K\) such that
\[
\mathfrak m(B_{r_j}(x_j))
=\inf_{x\in K}\mathfrak m(B_{r_j}(x))
=o(r_j^n).
\]
Meanwhile, by the Besicovitch differentiation theorem and the full support of \(\mathfrak m\), points \(a\) with
\[
\liminf_{r\downarrow0}\frac{\mathfrak m(B_r(a))}{\omega_nr^n}>0
\]
are dense.
Our goal is therefore to transfer this \(o(r_j^n)\) bound to such a point \(a\), thereby contradicting its positive lower density.

Fix a small \(t>0\) and let \(y\) vary in a suitable open subset of \(K\).
Extending the normal trajectory from \(x_j\) to \(y\) backward, we obtain a point \(a_t(x_j,y)\) for which \(x_j\) is the unique \(t\)-intermediate point between \(a_t(x_j,y)\) and \(y\).
Since $t$ is small, perturbations of \(a_t(x_j,y)\) shift this intermediate point almost rigidly, while those of \(y\) affect it only weakly, so that
\[
Z_t(\overline B_{r_j/2}(a_t(x_j,y)),\overline B_{r_j}(y))
\subset B_{r_j}(x_j)
\]
for all sufficiently large \(j\).
Applying \(\beta\)-log-concavity to this inclusion and using the minimality of \(x_j\) on \(K\), we obtain
\[
\begin{aligned}
\mathfrak m(B_{r_j}(x_j))
&\ge \beta \mathfrak m(\overline B_{r_j/2}(a_t(x_j,y)))^{1-t}
\mathfrak m(\overline B_{r_j}(y))^t\\
&\ge \beta \mathfrak m(\overline B_{r_j/2}(a_t(x_j,y)))^{1-t}
\mathfrak m(B_{r_j}(x_j))^t.
\end{aligned}
\]
However, the implicit function theorem allows us to choose \(y_j\) so that \(a_t(x_j,y_j)\) remains fixed at a point of positive lower density, contradicting this estimate.

The remainder of this note is organized as follows.
In Section~2, we review sub-Finsler structures and establish the short-time absence of conjugate points along almost all normal trajectories.
Section~3 carries out the above argument to prove Theorem~\ref{thm:intro-measure-rigidity}.
Finally, Section~4 refines these interpolation estimates to prove Theorem~\ref{thm:intro-distorted-regularity}. 

\section{Sub-Finsler Structures}
In this section, we briefly recall the basic notions of sub-Finsler geometry. For a detailed treatment of the sub-Riemannian case, we refer the reader to \cite{ABB}.

\subsection{Basic definitions}

Let \(M\) be a connected smooth manifold without boundary of dimension \(n\).
A smooth \emph{sub-Finsler structure} on \(M\) consists of a family of smooth vector fields \(X_1,\dots,X_k\) on \(M\) satisfying the \emph{H\"ormander condition}
\[
\operatorname{Lie}_q(X_1,\dots,X_k)=T_qM
\qquad\text{for every }q\in M,
\]
together with a family of norms \(\{\|\cdot\|_q\}_{q\in M}\) on \(\mathbb R^k\) that is smooth and fiberwise strongly convex, namely
\[
(q,u)\mapsto \|u\|_q\in C^\infty (M\times(\mathbb R^k\setminus\{0\}) ),
\qquad
D_u^2\left(\frac12\|\cdot\|_q^2\right)>0
\quad\text{on }\mathbb R^k\setminus\{0\}.
\]
The \emph{horizontal distribution} $\mathcal D$ is defined fiberwise by 
\(\mathcal D_q:=\operatorname{span}\{X_1(q),\dots,X_k(q)\}\), and its rank may vary from point to point.
Each \(\mathcal D_q\) is equipped with the induced norm
\[
F_q(v):=\min\left\{\|u\|_q:u\in\mathbb R^k,\,\sum_{i=1}^k u_iX_i(q)=v\right\}.
\]

A Lipschitz curve \(\gamma:[0,T]\to M\) is called \emph{admissible} if there exists a control \(u\in L^\infty([0,T],\mathbb R^k)\) such that 
\[
\dot\gamma(t)=\sum_{i=1}^k u_i(t)X_i(\gamma(t))
\qquad 
\text{for a.e.\ $t\in[0,T]$}.
\]
Its length is defined by
$
\ell(\gamma):=\int_0^T F_{\gamma(t)}(\dot\gamma(t))\,dt.
$
The sub-Finsler distance \(d\) on \(M\) is then given by
\[
d(x,y):=\inf\bigl\{\ell(\gamma):
\text{$\gamma$ admissible, $\gamma(0)=x$, $\gamma(T)=y$}\}.
\]
Since the norms \(\|\cdot\|_q\) are locally uniformly equivalent to the Euclidean norm, the Rashevskii--Chow theorem~\cite[Theorem~3.31]{ABB} implies that \(d\) is finite everywhere and induces the manifold topology.

On the cotangent bundle \(T^*M\), let \(\pi:T^*M\to M\) be the canonical projection and \(\sigma\) the canonical symplectic form.
The sub-Finsler Hamiltonian \(H:T^*M\to[0,\infty)\) is defined on each fiber \(T_q^*M\) by
\[
H(\lambda):=\frac12\left\|(\langle\lambda,X_i(q)\rangle)_{i=1}^k\right\|_{q,*}^2=\max_{u\in\mathbb R^k}
\left\{\sum_{i=1}^k u_i\langle\lambda,X_i(q)\rangle
-\frac12\|u\|_q^2\right\}.
\]
Here \(\|\cdot\|_{q,*}\) denotes the dual norm of \(\|\cdot\|_q\).
By Legendre duality, \(H\) is smooth on the open set \(\{H>0\}\).
On this set, the Hamiltonian vector field \(\vec H\) is defined by \(\sigma(\cdot,\vec H)=dH\), with local flow \(e^{t\vec H}\).
For each \(\lambda\in\{H>0\}\), the curves
\[
\lambda(t):=e^{t\vec H}(\lambda),
\qquad
\gamma_\lambda(t):=\pi\circ e^{t\vec H}(\lambda)
\]
are called the \emph{normal extremal} and the corresponding \emph{normal trajectory}, respectively.

\begin{proposition}[{cf.~\cite[Theorem~4.65]{ABB}}]\label{cor:short-time-midpoints}
Let \(K\subset\{H>0\}\) be compact. Then there exists \(T(K)>0\) such that, for every \(\lambda\in K\) and \(-T(K)\le s<t\le T(K)\), the restriction \(\gamma_\lambda|_{[s,t]}\) is the unique length minimizer among all admissible curves joining \(\gamma_\lambda(s)\) to \(\gamma_\lambda(t)\), up to reparametrization.
\end{proposition}

\begin{proof}
The argument of \cite[Theorem~4.65]{ABB} carries over to each $\lambda\in K$.
Uniformity of \(T(K)\) follows from smooth dependence on \(\lambda\) and the compactness of \(K\).
\end{proof}

\subsection{Absence of conjugate points}
\label{subsec:jacobi-curves}
As in Riemannian geometry, conjugate points along a normal trajectory can be characterized in terms of the associated Jacobi curve.

\begin{definition}[Conjugate points]
Let \(\lambda\in\{H>0\}\) and let \(s\not=t\).
The points \(\gamma_\lambda(s)\) and \(\gamma_\lambda(t)\) are said to be \emph{conjugate} along \(\gamma_\lambda\) if \(\lambda(s)\) is a critical point of the map
\[
\pi\circ e^{(t-s)\vec H}|_{T_{\gamma_\lambda(s)}^*M}.
\]
\end{definition}

\begin{definition}[Jacobi curves]
Let $\lambda\in \{H>0\}$. 
The \emph{vertical subspace} at $\lambda$ is 
\[
\mathcal V_{\lambda}:=\ker\pi_*|_{\lambda}= T_{\lambda}(T_{\pi(\lambda)}^*M),
\]
and the \emph{Jacobi curve} at $\lambda$ is the curve in the Lagrange Grassmannian of $T_\lambda(T^*M)$ defined by
\[
J_\lambda(t):=e^{-t\vec H}_*\mathcal V_{\lambda(t)}\subset T_{\lambda}(T^*M).
\]
\end{definition}

It follows immediately from the definitions that, for any \(s\not=t\), the points \(\gamma_\lambda(s)\) and \(\gamma_\lambda(t)\) are nonconjugate along \(\gamma_\lambda\) if and only if $J_\lambda(s)\cap J_\lambda(t)=\{0\}$.

To study these intersections, we express Jacobi curves locally as graphs in canonical coordinates \((q^i,p_i)_{i=1}^n\) on a chart of \(T^*M\), where \(\sigma=\sum_{i=1}^n dp_i\wedge dq^i\).
At each covector \(\lambda\), the vertical subspace and its horizontal counterpart,
\[
\mathcal V_\lambda=\operatorname{span}\left\{
\frac{\partial}{\partial p_i}\bigg|_\lambda
\right\}_{i=1}^n,
\qquad
\mathcal H_\lambda:=\operatorname{span}\left\{
\frac{\partial}{\partial q^i}\bigg|_\lambda
\right\}_{i=1}^n,
\]
decompose \(T_\lambda(T^*M)=\mathcal V_\lambda\oplus\mathcal H_\lambda\) into complementary Lagrangian subspaces.

Now fix a compact set \(K\subset\{H>0\}\) in these coordinates.
By continuity, we may shrink $T(K)>0$ so that 
$
T_\lambda(T^*M)
=
J_\lambda(t)\oplus\mathcal H_\lambda
$
 for all $\lambda\in K$ and $-T(K)<t<T(K)$.
Each \(J_\lambda(t)\) can therefore be written uniquely in the form
\[
J_\lambda(t)=\{\xi+S_\lambda(t)\xi:\xi\in\mathcal V_\lambda\},
\]
where \(S_\lambda(t):\mathcal V_\lambda\to\mathcal H_\lambda\) is a linear map depending smoothly on \((\lambda,t)\).
Since \(J_\lambda(t)\) is Lagrangian, the bilinear form \((\xi,\eta)\mapsto\sigma(\xi,S_\lambda(t)\eta)\) is symmetric on \(\mathcal V_\lambda\).

This representation leads to the following monotonicity property of Jacobi curves.
We include a short proof, since the equality case in Step~1 will also be used below.

\begin{proposition}[Monotonicity, {cf.~\cite[Corollary~15.5]{ABB}}]
\label{prop:monotonicity}
For \(\lambda\in K\) and \(-T(K)<s<t<T(K)\), we have
\[
J_\lambda(s)\cap J_\lambda(t)=\bigcap_{s\le \tau\le t}J_\lambda(\tau).
\]
\end{proposition}

\begin{proof}
\textbf{Step 1.}
If $\xi(\tau)\in J_\lambda(\tau)$ is a smooth section, then $\sigma(\xi(\tau),\dot\xi(\tau))\le 0$.
Indeed, writing $e^{\tau\vec H}_*\xi(\tau)=\sum_{i=1}^n a_i(\tau)\frac{\partial}{\partial p_i}|_{\lambda(\tau)}$, we obtain from the definition of the Lie derivative
\[
\begin{aligned}
e^{t\vec H}_*\dot\xi(t)
&=
\frac{d}{d\tau}\bigg|_{\tau=0}e^{-\tau\vec H}_*\left(\sum_{j=1}^n a_j(t+\tau)\frac{\partial}{\partial p_j}\bigg|_{\lambda(t+\tau)}\right)\\
&=
\sum_{j=1}^n \dot a_j(t)\frac{\partial}{\partial p_j}\bigg|_{\lambda(t)}+\sum_{j=1}^n a_j(t)\mathcal L_{\vec H} \frac{\partial}{\partial p_j}\bigg|_{\lambda(t)}.
\end{aligned}
\]
The preservation of $\sigma$ by the Hamiltonian flow and the positive semidefiniteness of the fiber Hessian of $H$ then give
\[
\begin{aligned}
\sigma(\xi(t),\dot\xi(t))
&=
\sum_{i,j=1}^n a_i(t)a_j(t)\sigma\left(\frac{\partial}{\partial p_i}\bigg|_{\lambda(t)},\mathcal L_{\vec H}\frac{\partial}{\partial p_j}\bigg|_{\lambda(t)}\right)\\
&=
-\sum_{i,j=1}^n a_i(t)a_j(t)\frac{\partial^2 H}{\partial p_i\partial p_j}\bigg|_{\lambda(t)}\\
&\le 0.
\end{aligned}
\]
Equality holds if and only if $\sum_{j=1}^n a_j(t)
\frac{\partial^2H}{\partial p_i\partial p_j}|_{\lambda(t)}=0$ for all $1\le i\le n$.

\textbf{Step 2.}
Fix \(\xi\in J_\lambda(s)\cap J_\lambda(t)\). By the uniqueness of the decomposition with respect to \(\mathcal V_\lambda\oplus\mathcal H_\lambda\), there exists \(\xi_0\in\mathcal V_\lambda\) such that
\[
\xi=\xi_0+S_\lambda(s)\xi_0
=\xi_0+S_\lambda(t)\xi_0.
\]
Consider the smooth section $\xi(\tau):=\xi_0+S_\lambda(\tau)\xi_0\in J_\lambda(\tau)$.
Since both \(\xi(\tau)-\xi\) and \(\dot\xi(\tau)\) belong to the Lagrangian subspace \(\mathcal H_\lambda\), we have
\[
\int_s^t\sigma(\xi(\tau),\dot\xi(\tau))\,d\tau = \int_s^t\sigma(\xi,\dot\xi(\tau))\,d\tau = \sigma(\xi,\xi(t))-\sigma(\xi,\xi(s))=0.
\]
By the nonpositivity established in Step 1, the integrand vanishes identically. 
Writing $e^{\tau\vec H}_*\xi(\tau)=\sum_{j=1}^n a_j(\tau)\frac{\partial}{\partial p_j}|_{\lambda(\tau)}$, the corresponding equality case gives
\[
\sum_{j=1}^n a_j(\tau)\frac{\partial^2H}{\partial p_i\partial p_j}(\lambda(\tau))
=
0,
\qquad
1\le i\le n.
\]
Combining this with the differentiation formula in Step 1, we obtain  $e^{\tau\vec H}_*\dot\xi(\tau)\in\mathcal V_{\lambda(\tau)}$ and hence $\dot\xi(\tau)\in J_\lambda(\tau)\cap \mathcal H_\lambda=\{0\}$.
It follows that \(\xi(\tau)=\xi\) for all \(s\leq\tau\leq t\), as desired.
\end{proof}

In the sub-Riemannian case, Agrachev, Barilari, and Rizzi~\cite[Proposition~5.23]{ABR} used the fiberwise quadratic structure of \(H\) to show that normal trajectories are ample on a nonempty Zariski-open subset of \(T_q^*M\).
Without this algebraic structure, we deduce short-time nonconjugacy directly from monotonicity and the H\"ormander condition.

\begin{theorem}[Absence of conjugate points]
\label{thm:absence-of-conjugate-points}
For every \(q\in M\) and a.e.\ \(\lambda\in K\cap T_q^*M\), the points \(q\) and \(\gamma_\lambda(t)\) are nonconjugate along \(\gamma_\lambda\) for all \(0<|t|<T(K)\).
\end{theorem}

\begin{proof}

Fix \(q\in M\). By definition, it suffices to establish either of the equivalent conditions
\[
\ker(\pi_*e^{t\vec H}_*|_{\mathcal V_\lambda})=\{0\}
\iff
\im(\pi_*e^{t\vec H}_*|_{\mathcal V_\lambda})=T_{\gamma_\lambda(t)}M
\]
for a.e.\ $\lambda\in K\cap T_q^*M$ and all $0<|t|<T(K)$.
Recall from the H\"ormander condition that the horizontal fields $X_1,\dots,X_k$ and their iterated Lie brackets span each tangent space.

\textbf{Step 1.}
For every $\lambda\in K\cap T_q^*M$ and $0<|t|<T(K)$, we claim that 
\[
\mathcal D_{\gamma_\lambda(t)}\subset \im(\pi_*e^{t\vec H}_*|_{\mathcal V_\lambda}).
\]
Fix a covector $\zeta=\sum_{j=1}^n\zeta_j\,dq^j|_{\gamma_\lambda(t)}\in T_{\gamma_\lambda(t)}^*M$ annihilating the image on the right.
By duality, it suffices to show that \(\zeta\) also annihilates the horizontal subspace \(\mathcal D_{\gamma_\lambda(t)}\) on the left.

To this end, we define $\xi\in J_\lambda(t)$ by 
\[
e^{t\vec H}_*\xi
=
\sum_{j=1}^n\zeta_j\frac{\partial}{\partial p_j}\bigg|_{\lambda(t)}
\in
\mathcal V_{\lambda(t)}.
\]
Since $e^{t\vec H}$ preserves the symplectic form $\sigma$ and $\zeta$ annihilates $\im(\pi_*e^{t\vec H}_*|_{\mathcal V_\lambda})$, we have $\sigma(\xi,v)=\langle \pi_*e^{t\vec H}_*v,\zeta\rangle=0$ for all $v\in \mathcal V_\lambda$, so that $\xi\in\mathcal V_\lambda\cap J_\lambda(t)$.
Proposition~\ref{prop:monotonicity} implies that the constant curve \(\xi(\tau)\equiv\xi\) is a section of \(J_\lambda(\tau)\) between $0$ and $t$, and the equality case in Step~1 of its proof at \(\tau=t\) gives
\[
\sum_{j=1}^n\zeta_j
\frac{\partial^2H}{\partial p_i\partial p_j}\bigg|_{\lambda(t)}=0,
\qquad 1\le i\le n.
\]
Since the kernel of the fiber Hessian of \(H\) at \(\lambda(t)\) is precisely the annihilator of \(\mathcal D_{\gamma_\lambda(t)}\), the claim follows.

\textbf{Step 2.}
Fix $0<|t|<T(K)$. For a.e.\ $\lambda\in K\cap T_q^*M$, we claim that 
\[
\operatorname{im}(\pi_*e^{t\vec H}_*|_{\mathcal V_\lambda})
=
T_{\gamma_\lambda(t)}M.
\]
Since the rank takes only finitely many values, the Lebesgue density theorem reduces the claim to verifying this equality at every density point in each level set $E:=\{\lambda\in K\cap T_q^*M:
\operatorname{rank}(\pi_*e^{t\vec H}_*|_{\mathcal V_\lambda})=r
\}$.

Fix a density point $\lambda_0\in E$. After reordering the coordinates if necessary, we may find a neighborhood $U\subset T_q^*M$ of $\lambda_0$ and smooth vector fields $W_{r+1},\dots,W_n$ near $\gamma_{\lambda_0}(t)$ such that
\[
\pi_*e^{t\vec H}_*\frac{\partial}{\partial p_{1}}\bigg|_{\lambda},
\dots,
\pi_*e^{t\vec H}_*\frac{\partial}{\partial p_{r}}\bigg|_{\lambda},
W_{r+1}|_{\gamma_\lambda(t)},
\dots,
W_n|_{\gamma_\lambda(t)}
\]
form a basis of $T_{\gamma_{\lambda}(t)}M$ for all $\lambda\in U$.
Define smooth vertical vector fields \(\widetilde X_1,\dots,\widetilde X_k\) on \(U\) by
\[
\widetilde X_i|_\lambda
:=
\sum_{j=1}^r a_{ij}(\lambda)\frac{\partial}{\partial p_j}\bigg|_\lambda,
\]
where \(a_{ij}(\lambda)\) is the \(j\)-th coefficient of \(X_i|_{\gamma_\lambda(t)}\) in this basis.
By the H\"ormander condition, it suffices to show that every iterated Lie bracket $Y$ and its vertical counterpart $\widetilde Y$ satisfy $
Y|_{\gamma_{\lambda_0}(t)}=\pi_*e^{t\vec H}_*(\widetilde Y|_{\lambda_0})$.

We illustrate the argument for brackets of length two. 
For any $f\in C^\infty(M)$, Step~1 and the rank assumption yield
\[
(X_if)\circ \pi\circ e^{t\vec H}=\widetilde X_i(f\circ \pi\circ e^{t\vec H})
\qquad
\text{on $E\cap U$}.
\]
Since $\lambda_0$ is a density point of $E$, both sides have the same differential at $\lambda_0$, and applying $\widetilde X_j|_{\lambda_0}$ gives
\[
X_jX_if(\gamma_{\lambda_0}(t))
=\widetilde X_j((X_if)\circ \pi\circ e^{t\vec H})(\lambda_0)
=
\widetilde X_j\widetilde X_i(f\circ \pi\circ e^{t\vec H})(\lambda_0).
\]
Antisymmetrizing in \(i,j\) and varying \(f\) yields \([X_i,X_j]|_{\gamma_{\lambda_0}(t)}=\pi_*e^{t\vec H}_*[\widetilde X_i,\widetilde X_j]|_{\lambda_0}\).
Since the same identity holds at every density point in \(E\cap U\), the argument iterates inductively to all higher brackets.

\textbf{Step 3.}
Since \(\mathbb Q\) is countable, Step~2 implies that for a.e.\ \(\lambda\in K\cap T_q^*M\), the relation \[\mathcal V_\lambda\cap J_\lambda(s)=\{0\}\] holds simultaneously for all rational 
$s$ with \(0<|s|<T(K)\).
For any such \(\lambda\) and any \(0<|t|<T(K)\), choosing a rational \(s\) strictly between \(0\) and \(t\) and applying Proposition~\ref{prop:monotonicity} yields
\[
\ker(\pi_*e^{t\vec H}_*|_{\mathcal V_\lambda})
=
\mathcal V_\lambda\cap J_\lambda(t)\subset\mathcal V_\lambda\cap J_\lambda(s)
=
\{0\},
\]
completing the proof.
\end{proof}

\section{Measure rigidity}

In this section, we work under the assumptions of Theorem~\ref{thm:intro-measure-rigidity}. Since the conclusion is local, we may identify \(U\) with a coordinate domain in \(\mathbb R^n\). All balls and norms below are Euclidean in these coordinates.
Our goal is to establish the two-sided estimate
\[
\mathfrak m(B_r(x))\asymp r^n
\qquad\text{as }r\downarrow0,
\]
locally uniformly in \(x\in U\).

\subsection{Local interpolation estimates}

In this subsection, we establish the geometric estimates needed to transfer measure bounds between small coordinate balls via geodesic interpolation.

\begin{lemma}[Geodesic extrapolation]
\label{lem:geodesic-extrapolation}
Let $p\in U$.
Then $U$ contains open neighborhoods $\mathcal P\Subset\mathcal A$ of $p$ and nonempty open sets $\mathcal Q\Subset\mathcal B$ such that the following hold.

\begin{enumerate}[wide]
\item For $0\le t\le 1$, each $(u,v)\in (\mathcal A\times\mathcal B)\cup(\mathcal B\times\mathcal A)$ admits a unique $t$-intermediate point $z_t(u,v)\in U$, smooth in $(t,u,v)$.

\item For $0\le t\le1/2$, there exist maps $a_t:\overline{\mathcal P}\times\overline{\mathcal Q}\to\mathcal A$ and $b_t:\overline{\mathcal P}\times\overline{\mathcal Q}\to\mathcal B$, smooth in $(t,x,y)$, such that 
\[
z_t(a_t(x,y),y)=x,\qquad z_t(b_t(x,y),x)=y,
\]
with $a_t(x,\cdot)$ and $b_t(\cdot,y)$ regular on dense subsets for $t>0$.
\end{enumerate}           
\end{lemma}

\begin{proof}
Let \(\lambda\in T_p^*M\cap\{H>0\}\) be a covector and \(K\subset\{H>0\}\) a compact neighborhood of \(\lambda\).
By Theorem 2.5, we may assume that \(\lambda\) belongs to the full-measure subset of \(K\cap T_p^*M\) given therein.

\textbf{Step 1.}
For sufficiently small $h>0$, the normal trajectory of $\lambda$ on $[-2h,2h]$ remains in $U$, and that of every covector in $K$ satisfies unique length-minimality and monotonicity.
By the choice of $\lambda$, nonconjugacy holds for the points
\[
p=\gamma_\lambda(0),
\qquad
q:=\gamma_\lambda(h),
\]
and monotonicity propagates it to every pair between the arcs $\gamma_\lambda([-h,0])$ and $\gamma_\lambda([h,2h])$.

Indeed, for every \(s\in[-h,0]\) and \(r\in[h,2h]\), the differential of the map
\[
\lambda'\longmapsto\bigl(\gamma_{\lambda'}(s),\gamma_{\lambda'}(r)\bigr)
\]
at \(\lambda\) has kernel \(J_\lambda(s)\cap J_\lambda(r)=\{0\}\).
By the inverse function theorem and Proposition~\ref{cor:short-time-midpoints}, for \((u,v)\) sufficiently close to \((\gamma_\lambda(s),\gamma_\lambda(r))\), the unique \(t\)-intermediate point \(z_t(u,v)\in U\) depends smoothly on \((t,u,v)\) for \(0\le t\le 1\).
Since the two arcs are compact, the same holds throughout $\mathcal A\times\mathcal B$ for sufficiently small open sets $\mathcal A,\mathcal B\subset U$ satisfying
\[
\gamma_\lambda([-h,0])\subset\mathcal A,
\qquad
\gamma_\lambda([h,2h])\subset\mathcal B.
\]
Reversibility then extends this conclusion from $\mathcal A\times\mathcal B$ to $\mathcal B\times\mathcal A$, proving~(1).

\textbf{Step 2.}
Nonconjugacy between $p$ and $q$ also ensures that $\lambda'\mapsto(\gamma_{\lambda'}(0),\gamma_{\lambda'}(h))$ is a local diffeomorphism at $\lambda$, with local inverse \(\Lambda\) near \((p,q)\).
By continuity, there exist open neighborhoods $\mathcal P\Subset\mathcal A$ of $p$ and $\mathcal Q\Subset\mathcal B$ of $q$  such that
\[
\Lambda(x,y)\in K,\qquad
\gamma_{\Lambda(x,y)}([-h,0])\subset\mathcal A,\qquad
\gamma_{\Lambda(x,y)}([h,2h])\subset\mathcal B
\]
for all $(x,y)\in\overline{\mathcal P}\times\overline{\mathcal Q}$.
Whenever $0\le t\le 1/2$, the formulas
\[
a_t(x,y):=\gamma_{\Lambda(x,y)}\left(-\frac{t}{1-t}h\right),
\qquad
b_t(x,y):=\gamma_{\Lambda(x,y)}\left(h+\frac{t}{1-t}h\right)
\]
define smooth maps from $\overline {\mathcal P}\times\overline {\mathcal Q}$ into $\mathcal A$ and $\mathcal B$, respectively. Unique length-minimality then yields the interpolation identities in~(2).

It remains to verify the density of regular points for $0<t\le 1/2$.
Given $(x,y)\in\overline{\mathcal P}\times\overline{\mathcal Q}$, the definition of $\Lambda$ yields
\[
a_t(x,\cdot)\circ\pi\circ e^{h\vec H}
=
\pi\circ e^{-\frac{t}{1-t}h\vec H}
\]
near $\Lambda(x,y)$ in $T_x^*M$.
Theorem~\ref{thm:absence-of-conjugate-points} provides a sequence \(\lambda_n\to\Lambda(x,y)\) in \(T_x^*M\) along which the right-hand side is regular, and the chain rule transfers this regularity to \(a_t(x,\cdot)\) along \(\gamma_{\lambda_n}(h)\to y\) in \(\mathcal Q\).
The case of $b_t(\cdot,y)$ is analogous, proving~(2).
\end{proof}

\begin{lemma}[Ball inclusions]
\label{lem:ball-inclusions}
In the setting of Lemma~\ref{lem:geodesic-extrapolation}, there exist constants \(r_0>0\) and \(0<t_0\le1/2\) such that 
\[
Z_{t}(\overline B_{r/2}(a_t(x,y)),\overline B_r(y))\subset B_r(x),\qquad 
Z_{t}(\overline B_{r/2}(b_t(x,y)),\overline B_{r}(x))\subset B_r(y)
\]
for all $(x,y)\in\overline{\mathcal P}\times\overline{\mathcal Q}$, whenever $0<t\le t_0$ and $0<r\le r_0$.
\end{lemma}

\begin{proof}
Write $(u,v)$ for either $(a_t(x,y),y)$ or $(b_t(x,y),x)$, so that by Lemma~\ref{lem:geodesic-extrapolation} both desired inclusions take the form
\[
Z_t(\overline B_{r/2}(u),\overline B_r(v))\subset B_r(z_t(u,v)).
\]
Since \(z_0(u',v')=u'\), smoothness yields $r_0>0$ such that 
\[
\|D_1z_t-\mathrm{Id}\|_{\mathrm{op}}=O(t),
\qquad
\|D_2z_t\|_{\mathrm{op}}=O(t)
\]
uniformly on $\overline B_{r_0/2}(u)\times\overline B_{r_0}(v)$.
For $0<r\le r_0$ and $(u',v')\in\overline B_{r/2}(u)\times\overline B_r(v)$, the mean value inequality gives
\[
|z_t(u',v')-z_t(u,v)|
\le (1+O(t))|u'-u|+O(t)|v'-v|
\le \left(\frac12+O(t)\right)r.
\]
Taking $0<t_0\le 1/2$ sufficiently small completes the proof.
\end{proof}

\subsection{Upper and lower bounds}

The proof of Theorem~\ref{thm:intro-measure-rigidity} consists of two parts. The main difficulty lies in establishing the lower bound, while the upper bound follows as a corollary.

\begin{proposition}[Lower bound]
It holds that 
\[
\mathfrak m(B_r(x))\gtrsim r^n
\qquad\text{as }r\downarrow0,
\]
locally uniformly in \(x\in U\).
\end{proposition}

\begin{proof}
Fix \(p\in U\) and choose the data as in Lemmas~\ref{lem:geodesic-extrapolation} and~\ref{lem:ball-inclusions}.
It suffices to establish the desired estimate uniformly on $\overline{\mathcal P}\cup\overline{\mathcal Q}$.
 
\textbf{Step 1.}
Suppose otherwise. By the lower semicontinuity of \(x\mapsto\mathfrak m(B_r(x))\), there exist \(x_j\in\overline{\mathcal P}\cup\overline{\mathcal Q}\) and \(r_j\downarrow0\) such that
\[
\mathfrak m(B_{r_j}(x_j))
=
\inf_{x\in\overline{\mathcal P}\cup\overline{\mathcal Q}}\mathfrak m(B_{r_j}(x))
=
o(r_j^n).
\]
By compactness and symmetry, we may assume, up to a subsequence, that \(x_j\to x_0\) in \(\overline{\mathcal P}\).
Then, for every $y\in\mathcal Q$, Lemma~\ref{lem:ball-inclusions} and $\beta$-log-concavity yield
\[
\begin{aligned}
\mathfrak m(B_{r_j}(x_j))
&\gtrsim
\mathfrak m(\overline B_{r_j/2}(a_{t_0}(x_j,y)))^{1-t_0}
\mathfrak m(\overline B_{r_j}(y))^{t_0}\\
&\ge
\mathfrak m(\overline B_{r_j/2}(a_{t_0}(x_j,y)))^{1-t_0}
\mathfrak m(B_{r_j}(x_j))^{t_0},
\end{aligned}
\]
where the second inequality follows from the minimality of \(x_j\).
Rearranging gives
\[
\mathfrak m(\overline B_{r_j/2}(a_{t_0}(x_j,y)))
\lesssim
\mathfrak m(B_{r_j}(x_j))=o(r_j^n).
\]

\textbf{Step 2.}
By Lemma~\ref{lem:geodesic-extrapolation}, there exists $y_0\in\mathcal Q$ such that $D_2a_{t_0}(x_0,y_0)$ is invertible; the implicit function theorem then guarantees that
\[
a_{t_0}(x,y)=a
\]
admits a solution $y\in\mathcal Q$ for all $(x,a)$ sufficiently close to $(x_0,a_{t_0}(x_0,y_0))$.
Using the Besicovitch differentiation theorem, we may fix such an $a$ satisfying
\[
\liminf_{r\downarrow0}\frac{\mathfrak m(B_r(a))}{r^n}>0.
\]
Since $x_j\to x_0$, we can eventually choose $y_j\in\mathcal Q$ satisfying $a_{t_0}(x_j,y_j)=a$.
Step~1 therefore yields $\mathfrak m(B_{r_j/2}(a))\lesssim\mathfrak m(B_{r_j}(x_j))=o(r_j^n)$, a contradiction.
\end{proof}

\begin{corollary}[Upper bound]
It holds that
\[
\mathfrak m(B_r(x))\lesssim r^n
\qquad\text{as }r\downarrow0,
\]
locally uniformly in \(x\in U\).
\end{corollary}

\begin{proof}
Fix \(p\in U\) and choose the data as in Lemmas~\ref{lem:geodesic-extrapolation} and~\ref{lem:ball-inclusions}.
For every $(x,y)\in\mathcal P\times\mathcal Q$, Lemma~\ref{lem:ball-inclusions} and $\beta$-log-concavity yield
\[
\mathfrak m(B_r(y))
\gtrsim
\mathfrak m(\overline B_{r/2}(b_{t_0}(x,y)))^{1-t_0}\mathfrak m(\overline B_r(x))^{t_0}
\gtrsim
r^{n(1-t_0)}\mathfrak m(B_r(x))^{t_0},
\]
where the second inequality follows from the preceding proposition.
Rearranging gives
\[
\left(\frac{\mathfrak m(B_r(x))}{r^n}\right)^{t_0}
\lesssim
\frac{\mathfrak m(B_r(y))}{r^n}.
\]
By the Besicovitch differentiation theorem, we may fix \(y\in\mathcal Q\) such that the right-hand side has finite limsup as \(r\downarrow0\). The desired upper bound follows.
\end{proof}

\begin{proof}[Proof of Theorem~\ref{thm:intro-measure-rigidity}]
By the preceding two estimates,
$
\mathfrak m(B_r(x))\asymp\nu(B_r(x))
$
locally uniformly in \(x\in U\) as \(r\downarrow0\).
Applying the Besicovitch differentiation theorem to both measures with respect to \(\mathfrak m+\nu\), we conclude that \(\mathfrak m\) and \(\nu\) are locally comparable on \(U\).
Taking \(V=-\log(d\mathfrak m/d\nu)\) completes the proof.
\end{proof}

\section{Geometric rigidity and density regularity}
We now turn to the proof of Theorem~\ref{thm:intro-distorted-regularity}, whose hypothesis we refer to as \(\Phi\)-log-concavity. Since the conclusions are local, we may identify \(U\) with a coordinate domain in \(\mathbb R^n\). All balls and norms below are Euclidean in these coordinates.
 By Theorem~\ref{thm:intro-measure-rigidity}, we have \(\mathfrak m|_U=e^{-V}\,dx\), where we choose the locally bounded representative
\[
V(x):=-\log\left(\liminf_{r\downarrow0}
\frac{\mathfrak m(\overline B_r(x))}{\omega_n r^n}\right).
\]

\subsection{Density and distortion estimates}
\label{subsec:density-distortion-estimates}
To establish the regularity of $V$, we compare its values at nearby points $x_1$ and $x_2$ via the triangle inequality
\[
|V(x_1)-V(x_2)|
\le
|V(x_1)-V(z)|+|V(x_2)-V(z)|,
\]
where $z=z_t(x_1,y_1)=z_t(x_2,y_2)$ is a common intermediate point.
This requires an upper bound on $|V(z_t(x,y))-V(x)|$ to control both terms on the right, together with a lower bound on the volume distortion coefficient
\[
v_t(x,y):=\left|\det\left(\frac1t D_2z_t(x,y)\right)\right|
\]
to invert $y\mapsto z_t(x,y)$ and guarantee the existence of $z$ within an explicit range of $|x_1-x_2|$.
We begin by refining Lemmas~\ref{lem:geodesic-extrapolation} and~\ref{lem:ball-inclusions} into a symmetric version.

\begin{lemma}[Two-sided inclusions]
\label{lem:two-sided-inclusions}
Let $p\in U$.
Then $U$ contains open neighborhoods $\mathcal P\Subset\mathcal A$ of $p$ and nonempty open sets $\mathcal Q\Subset\mathcal B$ such that the following hold.

\begin{enumerate}[wide]
\item For $0\le t\le 1$, each $(u,v)\in(\mathcal A\times\mathcal B)\cup(\mathcal B\times\mathcal A)$ admits a unique $t$-intermediate point $z_t(u,v)\in U$, smooth in $(t,u,v)$.

\item There exist constants $C,r_0>0$ and $0<t_0\le 1/2$ such that every \((x,y)\in\overline{\mathcal P}\times\overline{\mathcal Q}\) and \(0<t\le t_0\) admit a pair \((x',y')\in\mathcal A\times\mathcal B\) satisfying $x'=z_t(x,y)$, $x=z_t(x',y')$,
and
\[
Z_t(\overline B_r(x),\overline B_r(y))\subset\overline B_{(1+Ct)r}(x'),
\qquad
Z_t(\overline B_r(x'),\overline B_r(y'))\subset\overline B_{(1+Ct)r}(x),
\]
whenever $0<r\le r_0$.
\end{enumerate}
\end{lemma}

\begin{proof}
Choose \(\lambda\in T_p^*M\cap \{H>0\}\) such that \(\pm\lambda\) belong to the full-measure set provided by Theorem~\ref{thm:absence-of-conjugate-points}, and fix a compact neighborhood $K\subset \{H>0\}$ of $\pm\lambda$ as in Proposition~\ref{cor:short-time-midpoints}.

For sufficiently small $h>0$, the points $q_\pm:=\gamma_\lambda(\pm h)$ are both nonconjugate to $p=\gamma_\lambda(0)$, so the argument of Lemma~\ref{lem:geodesic-extrapolation} yields open neighborhoods $\mathcal A\subset U$ of $p$ and $\mathcal B\subset U$ of $q_\pm$ satisfying~(1).
With \(\Lambda\) as in Lemma~\ref{lem:geodesic-extrapolation} near \((p,q_+)\), the points
\[
x':=\gamma_{\Lambda(x,y)}(th),\qquad
y':=\gamma_{\Lambda(x,y)}((t-1)h)
\]
satisfy $x'=z_t(x,y)$ and $x=z_t(x',y')$ for small $t>0$, while $(x',y')\to(p,q_-)$ as $(t,x,y)\to(0,p,q_+)$.
Since $z_0(u',v')=u'$, smoothness yields $r_0>0$ such that
\[
\|D_1z_t-\mathrm{Id}\|_{\mathrm{op}}=O(t),
\qquad
\|D_2z_t\|_{\mathrm{op}}=O(t)
\]
uniformly on $\overline B_{r_0}(x)\times\overline B_{r_0}(y)$ and $\overline B_{r_0}(x')\times\overline B_{r_0}(y')$. 
The mean value inequality gives~(2) as in Lemma~\ref{lem:ball-inclusions}.
\end{proof}

\begin{proposition}[Density and distortion estimates]
\label{prop:density-distortion-estimates}
In the setting of Lemma~\ref{lem:two-sided-inclusions}, there exists a constant $C\ge 1$ such that
\[
|V(z_t(x,y))-V(x)|
\le
\Phi(t)+Ct,
\qquad 
v_t(x,y)
\ge 
C^{-1}\exp\left(-\frac{2\Phi(t)}{t}\right)
\]
for all $(x,y)\in\mathcal P\times\mathcal Q$ and $0<t\le t_0$.
\end{proposition}

\begin{proof}
\textbf{Step 1.}
Let \(x',y'\) be as constructed in the proof of Lemma~\ref{lem:two-sided-inclusions}, so that $x'=z_t(x,y)$ and $x=z_t(x',y')$.
Then \(\Phi\)-log-concavity yields
\[
\begin{gathered}
\frac{\mathfrak m(\overline B_{(1+Ct)r}(x'))}{\omega_n r^n}
\ge
e^{-\Phi(t)}\left(\frac{\mathfrak m(\overline B_r(x))}{\omega_n r^n}\right)^{1-t}\left(\frac{\mathfrak m(\overline B_r(y))}{\omega_n r^n}\right)^t,\\
\frac{\mathfrak m(\overline B_{(1+Ct)r}(x))}{\omega_n r^n}
\ge
e^{-\Phi(t)}\left(\frac{\mathfrak m(\overline B_r(x'))}{\omega_n r^n}\right)^{1-t}\left(\frac{\mathfrak m(\overline B_r(y'))}{\omega_n r^n}\right)^t.
\end{gathered}
\]
Taking lower limits as \(r\downarrow0\) and then logarithms, we obtain
\[
\begin{gathered}
V(x')\le (1-t)V(x)+tV(y)+\Phi(t)+O(t),\\
V(x)\le (1-t)V(x')+tV(y')+\Phi(t)+O(t).
\end{gathered}
\]
Since \(V\) is locally bounded, we conclude that 
\[
|V(x')-V(x)|\le\Phi(t)+O(t).
\]

\textbf{Step 2.}
Let $\sigma_1,\dots,\sigma_n\ge 0$ be the singular values of $\frac1tD_2z_t(x,y)$, and let $e_1,\ldots,e_n$ be an orthonormal basis of corresponding right singular vectors, so that $\|D_2z_t(x,y)e_i\|=t\sigma_i$ and $v_t(x,y)=\prod_{i=1}^n\sigma_i$.
Given $r,\varepsilon>0$, we replace $\overline B_r(y)$ in Step 1 by the rectangle
\[
R
:=
\left\{y+\sum_{i=1}^ns_ie_i:|s_i|\le\frac{r}{\sigma_i+\varepsilon}\right\}.
\]
Indeed, since \(\sigma_i|s_i|\le r\) for each \(i\), the orthogonality of the vectors \(D_2z_t(x,y)e_i\) and Taylor's formula at \((x,y)\) give
\[
Z_t(\overline B_r(x),R)\subset\overline B_{(1+O(t))r}(x')
\]
for all sufficiently small \(r>0\), where the implicit constant is independent of \(\varepsilon\).
Since local boundedness of $V$ implies
$
\mathfrak m(R)
\asymp r^n\prod_{i=1}^n(\sigma_i+\varepsilon)^{-1},
$
we may argue as in Step~1 to obtain
\[
-t\log \prod_{i=1}^n(\sigma_i+\varepsilon)\le V(x)-V(x')+\Phi(t)+O(t)\le 2\Phi(t)+O(t).
\]
Dividing by $t$ and letting $\varepsilon\downarrow0$ complete the proof.
\end{proof}

\begin{proposition}[Common intermediate points]
\label{prop:common-intermediate-points}
In the setting of Lemma~\ref{lem:two-sided-inclusions}, there exists a constant $c>0$ such that 
\[
z_t(x_1,\mathcal Q)\cap z_t(x_2,\mathcal Q)\not=\varnothing
\]
whenever $x_1,x_2\in\mathcal P$ and $0<t\le t_0$ satisfy $
|x_1-x_2|\le ct\exp(-\frac{2\Phi(t)}{t})$.
\end{proposition}

\begin{proof}
Fix \(y_0\in\mathcal Q\). If the proposition fails, then arbitrarily small $c>0$ admit $x_1,x_2\in\mathcal P$ and $0<t\le t_0$ satisfying this bound while $z_t(x_1,\mathcal Q)\cap z_t(x_2,\mathcal Q)=\varnothing$.
Define on $\overline{\mathcal Q}$ the continuous function
\[
f(y)
:=
\frac1t\exp\left(\frac{2\Phi(t)}t\right)|z_t(x_2,y)-z_t(x_1,y_0)|.
\]
As \(s\) increases from \(-\infty\), the downward-opening paraboloid \(y\mapsto s-|y-y_0|^2\) first touches the graph of \(f\) at some point \(y_*\in\overline{\mathcal Q}\).
This contact point minimizes \(f(y)+|y-y_0|^2\) over \(\overline{\mathcal Q}\), and comparison with \(y_0\) yields
\[
|y_*-y_0|^2\le f(y_0)\lesssim \frac1t\exp\left(\frac{2\Phi(t)}t\right)|x_2-x_1|\le c.
\]
Hence $y_*$ lies in $\mathcal Q$ for sufficiently small $c>0$.

Disjointness then implies $f(y_*)>0$, so the chain rule gives
\[
\nabla f(y_*)
=
\exp\left(\frac{2\Phi(t)}t\right)\left(\frac1tD_2z_t(x_2,y_*)\right)^\top
\frac{z_t(x_2,y_*)-z_t(x_1,y_0)}{|z_t(x_2,y_*)-z_t(x_1,y_0)|}.
\]
Since \(\|D_2z_t\|_{\mathrm{op}}=O(t)\), the singular values \(\sigma_i\) of \(\frac1tD_2z_t(x_2,y_*)\) are uniformly bounded. Taking norms and applying Proposition~\ref{prop:density-distortion-estimates}, we obtain
\[
\|\nabla f(y_*)\|
\ge
\exp\left(\frac{2\Phi(t)}t\right)\min_{1\le i\le n}\sigma_i
\gtrsim
\exp\left(\frac{2\Phi(t)}t\right)v_t(x_2,y_*)
\gtrsim
1.
\]
However, tangency at $y_*$ gives \(\|\nabla f(y_*)\|=2|y_*-y_0|\lesssim\sqrt c\), a contradiction for sufficiently small \(c>0\).
\end{proof}

\subsection{Proof of Theorem~\ref{thm:intro-distorted-regularity}}

\begin{proof}

Fix \(p\in U\) and let \(\mathcal P,\mathcal Q\) be as in Lemma~\ref{lem:two-sided-inclusions}.

\textbf{Step 1.} Density regularity (Rows 2--5 of Table~\ref{tab:distorted-regularity}). By Propositions~\ref{prop:density-distortion-estimates} and~\ref{prop:common-intermediate-points}, whenever \(x_1,x_2\in\mathcal P\) and \(0<t\le t_0\) satisfy
\[
|x_1-x_2|\le ct\exp\left(-\frac{2\Phi(t)}t\right),
\]
there exists a common intermediate point \(z\in z_t(x_1,\mathcal Q)\cap z_t(x_2,\mathcal Q)\), so that
\[
|V(x_1)-V(x_2)|
\le |V(x_1)-V(z)|+|V(x_2)-V(z)|
\le 2\Phi(t)+2Ct.
\]

If $\Phi(t)=o(1)$, the continuity of $V$ on $\mathcal P$ follows immediately by fixing $t>0$ small.

If $\Phi(t)=O(t\log(1/t))$, we may take \(t=|x_1-x_2|^\alpha\) in the preceding estimate for sufficiently small \(\alpha>0\) and sufficiently close distinct points \(x_1,x_2\in\mathcal P\). This gives
\[
|V(x_1)-V(x_2)|
\lesssim |x_1-x_2|^\alpha\log\frac1{|x_1-x_2|},
\]
and hence local Hölder continuity of every order below \(\alpha\).

If \(\Phi(t)=o(t\log(1/t))\), the same choice is admissible for every \(\alpha\in(0,1)\), yielding the desired conclusion.

Finally, if $\Phi(t)=O(t)$, then \(t\exp(-\frac{2\Phi(t)}t)\asymp t\), and the preceding estimate immediately yields local Lipschitz continuity of \(V\).

\textbf{Step 2.} Geometric rigidity when $\Phi(t)=o(t\log(1/t))$.
Suppose, for the sake of contradiction, that $\dim\mathcal D_p<n$.

We first observe that, for every \(y\in\mathcal Q\),
\[
D_2z_0(p,y)=0,
\qquad
\frac{d}{dt}\bigg|_{t=0}D_2z_t(p,y)\text{ is singular}.
\]
Indeed, the first claim follows from $z_0(p,y)=p$.
For the second, recall from the proof of Lemma~\ref{lem:two-sided-inclusions} that $t\mapsto z_t(p,y)$ is a normal trajectory from $p$, so its initial velocity lies in $\mathcal D_p$; differentiating in $y$ shows that $\frac{d}{dt}\big|_{t=0}D_2z_t(p,y)$ maps into $\mathcal D_p$.

Now fix \(y\in\mathcal Q\). Taylor's formula at \(t=0\) gives
\[
\frac1tD_2z_t(p,y)
=\frac{d}{ds}\bigg|_{s=0}D_2z_s(p,y)+O(t).
\]
Since the leading term is singular, the smoothness of the determinant gives \(v_t(p,y)=O(t)\).
However, Proposition~\ref{prop:density-distortion-estimates} gives
\[
\frac{v_t(p,y)}{t}
\gtrsim\exp\left(\log(1/t)-\frac{2\Phi(t)}t\right)
\to 
\infty,
\]
a contradiction.

\textbf{Step 3.} Density regularity when $\mathsf{BM}(K,\infty)$.
Steps 1 and 2 show that \(V\) is locally Lipschitz and the structure is Finsler on \(U\).
In particular, \(d\) is locally bi-Lipschitz equivalent to the Euclidean distance on $\mathcal P$.

Fix a strongly convex neighborhood of $p$ in $\mathcal{P}$, and take closed balls $\overline{B}_r(x_1)$ and $\overline{B}_r(x_2)$ in it with $0 < r < \vert{}x_1-x_2\vert{}$. We first claim that
\[
Z_{1/2}(\overline{B}_r(x_1),\overline{B}_r(x_2))
\subset
\overline{B}_{(1+C|x_1-x_2|^2)r}(z_{1/2}(x_1,x_2)).
\]
Indeed, let $\gamma, \widetilde{\gamma}: [0,1]\to\mathcal{P}$ be constant-speed minimizing geodesics joining $x_1$ to $x_2$ and $\widetilde{x}_1 \in \overline{B}_r(x_1)$ to $\widetilde{x}_2 \in \overline{B}_r(x_2)$, respectively.
Then both geodesics have length, and hence speed, at most $C|x_1-x_2|$.

Recall that the geodesic spray coefficients \(G(x,v)\) are positively homogeneous of degree two in \(v\), so that
\[
\|D_xG(x,v)\|_\mathrm{op}\le C|v|^2,
\qquad
\|D_vG(x,v)\|_\mathrm{op}\le C|v|
\]
uniformly for \(x\in\mathcal P\) and \(v\in\mathbb R^n\).
Writing \(w:=\gamma-\widetilde\gamma\) and applying the mean value inequality in each variable separately, we obtain
\[
\begin{aligned}
|\ddot w|
&=2|G(\gamma,\dot\gamma)-G(\widetilde\gamma,\dot{\widetilde\gamma})| \\
&\le C\bigl(|x_1-x_2|^2|w|+|x_1-x_2||\dot w|\bigr).
\end{aligned}
\]
By Young's inequality, \(2|w||\ddot w|\le |\dot w|^2+C|x_1-x_2|^2|w|^2\), so \(f:=|w|^2\) satisfies
$
\ddot f=2|\dot w|^2+2\langle w,\ddot w\rangle
\ge -C|x_1-x_2|^2f
$
and hence 
\[
\max_{[0,1]}f
\le r^2+\frac C8|x_1-x_2|^2\max_{[0,1]}f.
\]
Using that \(|x_1-x_2|\) is sufficiently small, we obtain
\[
|\gamma(1/2)-\widetilde\gamma(1/2)|
\le\sqrt{\max f}
\le (1+C|x_1-x_2|^2)r,
\]
which proves the claim.

Applying \(\mathsf{BM}(K,\infty)\) at \(t=1/2\) and letting \(r\downarrow0\) as in Step 1 of the proof of Proposition~\ref{prop:density-distortion-estimates}, we obtain
\[
V(z_{1/2}(x_1,x_2))
\le\frac{V(x_1)+V(x_2)}2+C|x_1-x_2|^2.
\]
Finally, the geodesic equation gives \(|\ddot\gamma|\le C|x_1-x_2|^2\), so Taylor's formula yields
\[
\left|z_{1/2}(x_1,x_2)-\frac{x_1+x_2}{2}\right|
\le C|x_1-x_2|^2.
\]
The Lipschitz continuity of \(V\) on \(\mathcal P\) therefore implies
\[
V\left(\frac{x_1+x_2}{2}\right)
\le\frac{V(x_1)+V(x_2)}2+C|x_1-x_2|^2,
\]
which proves the desired local semiconvexity.
\end{proof}

\medskip
\noindent\textbf{Acknowledgments.} The author is grateful to his advisor, Professor Bang-Xian Han, for suggesting this problem and for his guidance and encouragement throughout this work. This note grew out of early attempts to establish measure rigidity on Finsler manifolds via Alberti representations and the De Philippis--Rindler theorem, which eventually gave way to the direct geodesic-interpolation approach developed here for smooth sub-Finsler manifolds.

ChatGPT (OpenAI) and Gemini (Google) were used to discuss mathematical arguments and polish the exposition; the author takes full responsibility for the content of this note.

\end{document}